\documentclass[11pt,a4paper]{article}
\usepackage[T1]{fontenc}
\usepackage[utf8]{inputenc}
\usepackage{amsmath,amssymb,amsthm}
\usepackage{cite}
\usepackage[hidelinks]{hyperref}

\newcommand{\R}{\mathbb{R}}
\newcommand{\dd}{\mathrm d}

\newtheorem{theo}{Theorem}
\newtheorem{lemm}[theo]{Lemma}
\newtheorem{coro}[theo]{Corollary}
\theoremstyle{remark}
\newtheorem{rema}[theo]{Remark}

\title{A moment box for the planar three-body problem}
\author{Alexei Tsygvintsev\\[0.5ex]
\small UMPA, ENS de Lyon, 46 all\'ee d'Italie, 69364 Lyon Cedex 07, France\\
\small\texttt{alexei.tsygvintsev@ens-lyon.fr}}
\date{}

\begin{document}
\maketitle

\begin{abstract}
The planar Newtonian equal-mass three-body problem is considered. In the nonzero total angular momentum case, we obtain a necessary condition for the existence of a complete, bounded motion without positional syzygies. Namely, if $a,b,c$ stand for the individual angular momenta of the three bodies, this condition reads $0<a,b,c<2k/3$ for $k>0$ (the moment box). If one of the moments lies outside this interval, an explicit bound on the time to the first syzygy is given in at least one of the two time directions. For periodic orbits, more precise relations between the extrema of individual angular momenta and geometrical parameters of isosceles configurations are provided. The proof is based on the analysis of critical points of individual angular momenta and three scalar Riccati equations. No assumption on the sign of the energy is made.

\end{abstract}



\section{Introduction}

A generalized syzygy occurs when either the positions or the velocities of the three bodies are collinear. In this work, only positional syzygies are studied. For zero total angular momentum, the existence of syzygies in the three-body problem is closely related to a result of Montgomery \cite{Montgomery}. In the works \cite{Tsyg23CR,Tsyg23NL,Tsyg24}, conditions for the occurrence of collinear configurations and estimates for their times of occurrence were studied using the Wintner--Conley and Riccati equations.

The nonzero total angular momentum case is a natural continuation of these studies. In this article, this case is considered for equal masses only. The scalar Riccati equation for the logarithmic derivative of the triangle area (see \cite{Tsyg23CR} for details) no longer has a definite sign on its right-hand side. Instead, we propose to study three scalar Riccati equations associated with the individual angular momenta of the three bodies. Our method is based on the analysis of critical points of individual angular momenta and the fixed sign of their second derivatives at these points whenever the corresponding moment lies outside a certain interval.

Our main result is a necessary condition on the individual angular momenta $0<a,b,c<2k/3$ for $k>0$, for every complete (i.e., defined for all $t\in\mathbb{R}$), bounded solution without positional syzygies. If at some instant one of these moments lies outside this interval, we provide an explicit bound on the time to the first syzygy in at least one of the two time directions. The proof does not require any assumption on the sign of the total energy.

\section{The equations of motion and critical points}

We assume that $m_1=m_2=m_3=1$ and set the gravitational constant equal to one. Let $q_i\in\R^2$ be the position vectors of the three bodies in the center-of-mass frame, so that $q_1+q_2+q_3=0$.

Let
\begin{equation}
 x=r_{23}^2,\quad y=r_{31}^2,\quad z=r_{12}^2,\qquad
 \rho_1=x^{-3/2},\quad\rho_2=y^{-3/2},\quad\rho_3=z^{-3/2},
\end{equation}
where $r_{ij}=|q_i-q_j|$. The equations of motion are
\begin{equation}
 \ddot q_i=\sum_{j\ne i}\frac{q_j-q_i}{r_{ij}^3},\qquad i=1,2,3.
\end{equation}
The individual angular momenta and the total angular momentum are defined by
\begin{equation}
 a=\det(q_1,\dot q_1),\quad b=\det(q_2,\dot q_2),\quad
 c=\det(q_3,\dot q_3),\qquad k=a+b+c.
\end{equation}
In what follows, we assume that $k>0$ (the case $k<0$ is obtained by a simple reflection). We introduce the notation
\begin{equation}
 \Delta=\det(q_1,q_2),\quad D=\dot\Delta,\quad
 Q=2(a^2+b^2+c^2)-k^2.
\end{equation}
The signed area of the triangle formed by the three bodies is then $3\Delta/2$. By Heron's formula,
\begin{equation}\label{heron}
 2xy+2yz+2zx-x^2-y^2-z^2=36\Delta^2.
\end{equation}
Thus, the condition for a positional syzygy is $\Delta=0$.


\begin{lemm}\label{system}
On each interval without positional syzygies, the following closed system holds:
\begin{align}
 \Delta\dot x&=(D+c-b)x+(a-2k/3)(y-z),\label{dx}\\
 \Delta\dot y&=(D+a-c)y+(b-2k/3)(z-x),\label{dy}\\
 \Delta\dot z&=(D+b-a)z+(c-2k/3)(x-y),\label{dz}\\
 \dot a&=\Delta(\rho_3-\rho_2),\quad
 \dot b=\Delta(\rho_1-\rho_3),\quad
 \dot c=\Delta(\rho_2-\rho_1),\label{mom}\\
 \dot\Delta&=D,\qquad
 \dot D=-2\Delta(\rho_1+\rho_2+\rho_3)+\frac{D^2-Q}{2\Delta}.\label{area}
\end{align}
The system is invariant under simultaneous cyclic permutations of $(x,y,z)$ and $(a,b,c)$.
\end{lemm}

\begin{proof}
We first derive the equations for the squares of the mutual distances.
Since the center of mass is at the origin, we have
\begin{equation}\label{cmrelation}
 q_3=-q_1-q_2,\qquad \dot q_3=-\dot q_1-\dot q_2.
\end{equation}
If $\Delta\ne0$, the vectors $q_1,q_2$ form a basis of the plane. Hence,
there exist scalar functions $\alpha,\beta,\gamma,\delta$ such that
\begin{equation}\label{veldecomp}
 \dot q_1=\alpha q_1+\beta q_2,\qquad
 \dot q_2=\gamma q_1+\delta q_2.
\end{equation}
By the definitions of the individual angular momenta and $D=\dot\Delta$, we have
\begin{align}
 a&=\beta\Delta, & b&=-\gamma\Delta,\label{abbasic}\\
 c&=(\beta+\delta-\alpha-\gamma)\Delta,
 &D&=(\alpha+\delta)\Delta.\label{cDbasic}
\end{align}
Indeed, the expression for $c$ follows from $q_3=-q_1-q_2$, while the expression for $D$ follows by differentiating $\Delta=\det(q_1,q_2)$.

Solving these four linear equations, we obtain
\begin{align}
 \alpha&=\frac{D+a+b-c}{2\Delta},
 &\beta&=\frac{a}{\Delta},\label{alphabeta}\\
 \gamma&=-\frac{b}{\Delta},
 &\delta&=\frac{D-a-b+c}{2\Delta}.\label{gammadelta}
\end{align}
Thus,
\begin{align}
 \Delta\dot q_1&=\frac{D+a+b-c}{2}\,q_1+a q_2,\label{dq1}\\
 \Delta\dot q_2&=-bq_1+\frac{D-a-b+c}{2}\,q_2.\label{dq2}
\end{align}

We introduce the three side vectors of the triangle formed by the bodies:
\begin{equation}\label{sidevectors}
 e_x=q_2-q_3=q_1+2q_2,\qquad
 e_y=q_1-q_3=2q_1+q_2,\qquad
 e_z=q_1-q_2.
\end{equation}
Their squared lengths are
\begin{equation}\label{sidelen}
 x=\langle e_x,e_x\rangle,\qquad
 y=\langle e_y,e_y\rangle,\qquad
 z=\langle e_z,e_z\rangle.
\end{equation}
From \eqref{dq1}--\eqref{dq2}, $k=a+b+c$, and the definition of $e_x$, it follows that
\begin{align}
 \Delta\dot e_x
 &=\Delta(\dot q_1+2\dot q_2)\\
 &=\frac{D+a-3b-c}{2}\,q_1+(D-b+c)q_2\\
 &=\frac{D+c-b}{2}\,e_x+\frac{3a-2k}{2}\,q_1.\label{dex}
\end{align}
Similarly, writing the coefficients explicitly, we obtain
\begin{align}
 \Delta\dot e_y
 &=\Delta(2\dot q_1+\dot q_2)\\
 &=(D+a-c)q_1+\frac{D+3a-b+c}{2}q_2\\
 &=\frac{D+a-c}{2}\,e_y+\frac{2k-3b}{2}\,q_2,\label{dey}\\
 \Delta\dot e_z
 &=\Delta(\dot q_1-\dot q_2)\\
 &=\frac{D+a+3b-c}{2}q_1
   +\frac{-D+3a+b-c}{2}q_2\\
 &=\frac{D+b-a}{2}\,e_z
   +\frac{2k-3c}{2}(q_1+q_2).\label{dez}
\end{align}
Here we have used only the identity $k=a+b+c$ and \eqref{sidevectors}.

The scalar products appearing when differentiating the squared lengths can be expressed in terms of $x,y,z$ as follows:
\begin{align}
 3\langle q_1,e_x\rangle&=y-z,\label{scalex}\\
 3\langle q_2,e_y\rangle&=x-z,\label{scaley}\\
 3\langle q_1+q_2,e_z\rangle&=y-x.\label{scalez}
\end{align}
For example,
\begin{equation}\label{exampleproduct}
 y-z=|2q_1+q_2|^2-|q_1-q_2|^2
     =3\langle q_1,q_1+2q_2\rangle.
\end{equation}
Since $\dot x=2\langle e_x,\dot e_x\rangle$, with analogous expressions for $\dot y,\dot z$, substitution of \eqref{dex}--\eqref{scalez} yields
\begin{align}
 \Delta\dot x
   &=(D+c-b)x+\frac{3a-2k}{3}(y-z),\label{xexpanded}\\
 \Delta\dot y
   &=(D+a-c)y+\frac{2k-3b}{3}(x-z),\label{yexpanded}\\
 \Delta\dot z
   &=(D+b-a)z+\frac{2k-3c}{3}(y-x).\label{zexpanded}
\end{align}
These are precisely equations \eqref{dx}--\eqref{dz}. Thus, for given functions $\Delta,D,a,b,c$ and the constant $k$, these equations form the following \emph{linear system} in $x,y,z$:
\begin{equation}\label{linearxyz}
 \Delta\frac{\dd}{\dd t}
 \begin{pmatrix}x\\y\\z\end{pmatrix}
 =\begin{pmatrix}
 D+c-b & a-2k/3 & -a+2k/3\\
 -b+2k/3 & D+a-c & b-2k/3\\
 c-2k/3 & -c+2k/3 & D+b-a
 \end{pmatrix}
 \begin{pmatrix}x\\y\\z\end{pmatrix}.
\end{equation}

We now prove the equations for the individual angular momenta. For example, for the second body, Newton's equations give
\begin{align}
 \dot b
 &=\det(q_2,\ddot q_2)\\
 &=\rho_3\det(q_2,q_1)+\rho_1\det(q_2,q_3)\\
 &=\Delta(\rho_1-\rho_3).\label{dbproof}
\end{align}
The other two equations in \eqref{mom} are obtained by cyclic permutation.

Finally, let $\Delta_2=\det(\dot q_1,\dot q_2)$. It follows directly from \eqref{alphabeta}--\eqref{gammadelta} that
\begin{align}
 4\Delta\Delta_2
 &=D^2-(a+b-c)^2+4ab\\
 &=D^2-Q.\label{delta2proof}
\end{align}
Writing the accelerations in the basis $q_1,q_2$, we obtain
\begin{align}
 \ddot q_1&=-(\rho_3+2\rho_2)q_1+(\rho_3-\rho_2)q_2,\label{acc1}\\
 \ddot q_2&=(\rho_3-\rho_1)q_1-(\rho_3+2\rho_1)q_2.\label{acc2}
\end{align}
Thus, differentiating $\Delta=\det(q_1,q_2)$ twice, we find
\begin{align}
 \ddot\Delta
 &=\det(\ddot q_1,q_2)+2\Delta_2
   +\det(q_1,\ddot q_2)\\
 &=-2\Delta(\rho_1+\rho_2+\rho_3)+2\Delta_2.\label{ddeltaproof}
\end{align}
Together with \eqref{delta2proof}, this proves \eqref{area}.
\end{proof}


\begin{lemm}[Critical points]\label{critical}
If $\dot b=0$ at a time which is not a positional syzygy, then $x=z$ and
\begin{equation}\label{criticalformula}
 \ddot b=\frac{3b(2x+y)-k(4x-y)}{2x^{5/2}},\qquad 0<y<4x.
\end{equation}
In particular,
\begin{equation}\label{forbidden}
 b\le0\ \Longrightarrow\ \ddot b<0,\qquad
 b\ge\frac{2k}{3}\ \Longrightarrow\ \ddot b>0
 \quad\text{when }\dot b=0.
\end{equation}
\end{lemm}

\begin{proof}
It follows from \eqref{mom} that $\dot b=0$ is equivalent to $x=z$. At such a time,
\begin{equation}
 \ddot b=-\frac32\Delta x^{-5/2}(\dot x-\dot z).
\end{equation}
Subtracting \eqref{dz} from \eqref{dx} when $x=z$ yields
\begin{equation}
 \Delta(\dot x-\dot z)=\frac{k(4x-y)-3b(2x+y)}3.
\end{equation}
This implies \eqref{criticalformula}. The strict triangle inequality $\sqrt y<2\sqrt x$ gives $y<4x$. For $b\le0$, the numerator in \eqref{criticalformula} is strictly negative, while for $b\ge2k/3$ it is at least $3ky>0$.
\end{proof}

At a critical point of $b$, we introduce the parameter
$\tau=y/x\in(0,4)$ and the function
\begin{equation}\label{beta}
 \beta_k(\tau)=\frac{k(4-\tau)}{3(2+\tau)}.
\end{equation}
Then \eqref{criticalformula} can be written as
\begin{equation}\label{threshold}
 \ddot b=\frac{3(2+\tau)}{2x^{3/2}}
 \bigl(b-\beta_k(\tau)\bigr).
\end{equation}
The function $\beta_k$ is strictly decreasing and maps
$(0,4)$ onto $(0,2k/3)$.

\section{Scalar Riccati equations}

\begin{lemm}[Three scalar channels]\label{riccati}
On an interval without positional syzygies, we define
\begin{equation}
 u_a=\frac{D+b-c}{2\Delta},\quad
 u_b=\frac{D+c-a}{2\Delta},\quad
 u_c=\frac{D+a-b}{2\Delta}.
\end{equation}
Then the following identities hold:
\begin{align}
 \dot u_a+u_a^2&=-\frac32(\rho_2+\rho_3)+\frac{a(2k-3a)}{4\Delta^2},\label{ua}\\
 \dot u_b+u_b^2&=-\frac32(\rho_3+\rho_1)+\frac{b(2k-3b)}{4\Delta^2},\label{ub}\\
 \dot u_c+u_c^2&=-\frac32(\rho_1+\rho_2)+\frac{c(2k-3c)}{4\Delta^2}.\label{uc}
\end{align}
\end{lemm}

\begin{proof}
It is sufficient to prove \eqref{ub}. Let $N=D+c-a$. From \eqref{mom} and \eqref{area}, it follows that
\begin{equation}
 \dot N=-3\Delta(\rho_1+\rho_3)+\frac{D^2-Q}{2\Delta}.
\end{equation}
Thus,
\begin{align}
 \dot u_b+u_b^2&=\frac{\dot N}{2\Delta}-\frac{ND}{2\Delta^2}+\frac{N^2}{4\Delta^2}\\
 &=-\frac32(\rho_1+\rho_3)+\frac{(c-a)^2-Q}{4\Delta^2}.
\end{align}
The identity $(c-a)^2-Q=b(2k-3b)$ completes the proof.
\end{proof}

For comparison, let
\begin{equation}
 u=\frac{D}{2\Delta}.
\end{equation}
It follows from \eqref{area} that
\begin{equation}\label{classicalriccati}
 \dot u+u^2
 =-(\rho_1+\rho_2+\rho_3)
 -\frac{Q}{4\Delta^2}.
\end{equation}
Unlike \eqref{classicalriccati}, which contains the
sign-indefinite term $-Q/(4\Delta^2)$, the last term
in \eqref{ub} is nonpositive precisely when
$b\notin(0,2k/3)$.
To apply the comparison argument, it is sufficient
to ensure that this condition is preserved.

\begin{lemm}[Monotonicity]\label{trap}
Assume that the initial configuration is not a positional syzygy, and that one of the following conditions holds:
\begin{equation}\label{trapcond}
 \text{(A)}\quad b(0)\le0,\ \dot b(0)\le0,
 \qquad\text{or}\qquad
 \text{(B)}\quad b(0)\ge2k/3,\ \dot b(0)\ge0.
\end{equation}
Then, for positive times, as long as the solution
exists and no positional syzygy occurs, $b$ is
strictly decreasing in case (A) and strictly
increasing in case (B).
In both cases, $b(2k-3b)\le0$.
\end{lemm}

\begin{proof}
In case (A), if $\dot b(0)=0$, then $\ddot b(0)<0$ by \eqref{forbidden}. Thus, $\dot b<0$ for sufficiently small positive $t$. If $\dot b$ vanished for the first time at some $t_1>0$, then $b(t_1)\le0$ and $\ddot b(t_1)\ge0$, contradicting \eqref{forbidden}. Case (B) is proved similarly.
\end{proof}

\section{The individual moments box}

\begin{theo}[The box for bounded complete orbits]\label{boundedbox}
Let us consider a solution defined for all $t\in\R$
and assume that $r_{ij}(t)\le R$
for all $i\ne j$ and $t\in\R$.
If, at some time $t_0$, at least one of the individual
angular momenta does not belong to $(0,2k/3)$,
then a positional syzygy occurs at some time $t_*$
satisfying
\begin{equation}\label{twosided}
 |t_*-t_0|<\frac{\pi R^{3/2}}{\sqrt3}.
\end{equation}
In particular, every bounded, complete solution
without positional syzygies satisfies
$0<a(t),b(t),c(t)<2k/3$ for all $t\in\R$.
\end{theo}

\begin{proof}
It is sufficient to consider the angular momentum $b$.
Suppose that $b(t_0)\notin(0,2k/3)$.
If $\Delta(t_0)=0$, the conclusion is immediate.
Thus, we assume that $\Delta(t_0)\ne0$.

If $b(t_0)\le0$ and $\dot b(t_0)\le0$, then by
Lemma~\ref{trap}, we have $b(t)\le0$ up to the
first subsequent positional syzygy.
By \eqref{ub} and the bounds on the mutual distances,
\begin{equation}
 \dot u_b+u_b^2\le-\frac32(r_{23}^{-3}+r_{12}^{-3})
 \le-\frac3{R^3}=-\lambda^2,
 \qquad \lambda=\frac{\sqrt3}{R^{3/2}}.
\end{equation}
Consequently,
\begin{equation}
 \frac{\mathrm d}{\mathrm dt}
 \arctan\frac{u_b}{\lambda}
 \le-\lambda.
\end{equation}

Integrating this inequality from $t_0$ to $t$, we obtain
\begin{equation}
 \arctan\frac{u_b(t)}{\lambda}
 \le
 \arctan\frac{u_b(t_0)}{\lambda}
 -\lambda(t-t_0).
\end{equation}

Since the left-hand side is strictly greater than
$-\pi/2$, we must have
\begin{equation}
 t-t_0<
 \frac{1}{\lambda}
 \left(\frac{\pi}{2}
 +\arctan\frac{u_b(t_0)}{\lambda}\right)
 <\frac{\pi}{\lambda}.
\end{equation}
Thus, a continuation without positional syzygies
is impossible beyond this time.

The same argument applies when $b(t_0)\ge2k/3$
and $\dot b(t_0)\ge0$.

It remains to consider the cases
$b(t_0)\le0$, $\dot b(t_0)>0$, and
$b(t_0)\ge2k/3$, $\dot b(t_0)<0$.
In these cases, we reverse time and reflect the plane:
$\widetilde q_i(s)=S q_i(t_0-s)$, where $S$ is an
orthogonal linear map with $\det S=-1$.
This transformation preserves the values of
$a,b,c,k$, reverses the signs of the derivatives
of the individual angular momenta, and leaves
the mutual distances unchanged.
In particular,
$\widetilde b(s)=b(t_0-s)$ and
$\widetilde b'(s)=-\dot b(t_0-s)$.
Therefore, the preceding argument applies to
$\widetilde q_i$. We obtain a positional syzygy
in the past with the same time bound.

For $a$ and $c$, the proof follows by cyclic
permutation.

\end{proof}

\begin{rema}
For $k<0$, the same theorem holds with the interval
$(0,2k/3)$ replaced by $(2k/3,0)$.
Indeed, a reflection of the plane changes the signs
of $a,b,c,k$, while preserving the mutual distances
and the times of positional syzygies.
\end{rema}

\section{Periodic motions}

\begin{theo}[The periodic moment box]\label{periodic}
Let the solution be periodic and free of positional syzygies. Then, for all $t$,
\begin{equation}\label{box}
 \boxed{\quad 0<a(t),\ b(t),\ c(t)<\frac{2k}{3}\quad}.
\end{equation}
More precisely, let $t_-$ and $t_+$ be the times of the global minimum and maximum of $b$ over one period, respectively, and let $\tau_\pm=y(t_\pm)/x(t_\pm)$. Then
\begin{equation}\label{extrema}
 0<\beta_k(\tau_-)\le b_{\min}\le b_{\max}\le\beta_k(\tau_+)<\frac{2k}{3}.
\end{equation}
In particular, $\tau_+\le\tau_-$. Similar statements hold for $a$ and $c$.
\end{theo}

\begin{proof}
At the minimum, we have $\dot b=0$, $\ddot b\ge0$, and at the maximum, $\dot b=0$, $\ddot b\le0$. Applying \eqref{threshold}, we obtain \eqref{extrema}. Since $\beta_k$ is strictly decreasing, we have $\tau_+\le\tau_-$. Cyclic permutation completes the proof.
\end{proof}

\begin{coro}\label{periodtest}
If, for a periodic solution, at some time $t_0$ at least one of the individual angular momenta does not belong to $(0,2k/3)$, then a positional syzygy occurs on the interval $[t_0,t_0+T]$, where $T$ is the period of the solution.
\end{coro}

\begin{proof}
Otherwise, by periodicity, the whole orbit is free of positional syzygies, which contradicts Theorem~\ref{periodic}.
\end{proof}

\section*{Use of generative AI}

OpenAI's ChatGPT was used for English language
correction and discussion of mathematical calculations.
The author verified the mathematical content
and takes full responsibility for the manuscript.

\section*{Declaration of interests}
The author does not work for, advise, own shares in, or receive funds from any organization that could benefit from this article, and has declared no affiliation other than his research organization.

\end{document}